\documentclass[11pt]{amsart}
\usepackage[T1]{fontenc}
\usepackage[utf8]{inputenc}
\usepackage{lmodern}
\usepackage{amssymb}
\usepackage{amsmath}
\usepackage{microtype}
\usepackage[margin=1.1in]{geometry}
\usepackage{parskip}
\usepackage[dvipsnames]{xcolor}
\definecolor{navy}{HTML}{0A2A6E}
\usepackage{tikz}
\usetikzlibrary{arrows.meta,calc,decorations.markings,positioning,shapes.geometric,shapes.misc,fit,backgrounds}
\usepackage{booktabs}
\usepackage{array}
\usepackage{enumitem}
\usepackage[
  colorlinks=true,
  linkcolor=navy,
  citecolor=navy,
  urlcolor=navy,
  pdftitle={The penchant of a T0-quasi-metric space},
  pdfauthor={Yae U. Gaba},
  pdfsubject={54E35, 54E50, 54E15, 47H09},
  pdfkeywords={quasi-metric space; T0 quasi-metric; penchant; disymmetry; asymmetric invariant; conservation law; signed per-point invariant; trichotomy; q-hyperconvex hull; Isbell hull; Smyth completeness; right K-completeness}
]{hyperref}

\newtheorem{theorem}{Theorem}[section]
\newtheorem{proposition}[theorem]{Proposition}
\newtheorem{lemma}[theorem]{Lemma}
\newtheorem{corollary}[theorem]{Corollary}
\theoremstyle{definition}
\newtheorem{definition}[theorem]{Definition}
\newtheorem{example}[theorem]{Example}
\newtheorem{question}[theorem]{Question}
\theoremstyle{remark}
\newtheorem{remark}[theorem]{Remark}

\newcommand{\RR}{\mathbb{R}}
\newcommand{\NN}{\mathbb{N}}

\newcommand{\ds}{d^{\mathrm{s}}}
\newcommand{\dinv}{d^{-1}}
\newcommand{\Qhull}{Q}
\newcommand{\penchant}{\ell}
\newcommand{\disym}{F}
\numberwithin{equation}{section}

\title[The penchant of a $T_0$-quasi-metric space]{The penchant of a $T_0$-quasi-metric space}

\author{Ya\'e U.~Gaba}
\address{AI Research and Innovation Nexus for Africa (AIRINA Labs), AI.Technipreneurs, Cotonou, B\'enin; Sefako Makgatho Health Sciences University (SMU), Pretoria, South Africa; African Center for Advanced Studies (ACAS), Yaound\'e, Cameroun}
\email{yae.gaba@airinalabs.africa}


\begin{document}

\begin{abstract}
On a finite $T_0$-quasi-metric space $(X, d)$ we introduce the \emph{penchant at a point}
\begin{equation*}
    \penchant(x) \;=\; \sum_{y \in X \setminus \{x\}} \!\left[ d(x, y) - d(y, x) \right],
\end{equation*}
and the \emph{penchant of the space}, the function $\penchant \colon X \to \RR$ sending $x \mapsto \penchant(x)$. The penchant is a signed per-point invariant that vanishes identically on metrics, promotes the Y{\i}ld{\i}z--Javanshir pair disymmetry $\disym_d(x, y) = d(x, y) - d(y, x)$ to a per-point scalar by ordered summation, and satisfies the conservation law $\sum_{x \in X} \penchant(x) = 0$. Three structural results follow. The sign of $\penchant(x)$ classifies each point as forward-leaning, neutral, or backward-leaning, and the conservation law forces a finite-case class dichotomy (null or balanced; strict forward-uniform and strict backward-uniform classes are empty on non-empty finite spaces); a window-level trichotomy survives on the upper naturals $(\NN, u)$ along the natural exhaustion. On the $q$-hyperconvex hull windows of $(\NN, u)$ the linear-rescaled penchant is a continuous affine profile of relative position, carrying $+\overline{t}/2$ at the forward boundary and $-\overline{t}/2$ at the backward boundary; the quadratic rescaling vanishes. A natural eventually-uniform-positive implication of right $K$-completeness fails on $(\NN, u)$; a residual sum-invariance survives.
\end{abstract}

\maketitle

\section{Introduction}\label{sec:intro}

On the upper naturals $(\NN, u)$ with $u(m, n) = (n - m)^+$, the integers $0$ and $5$ are very different geometrically: $0$ can reach $5$ at cost $5$, while $5$ can reach $0$ at zero cost. The forward budget of $0$ --- the total cost to go out --- is strictly larger than its inbound budget. The integer $5$ is the opposite: everything reaches it cheaply, it reaches others expensively. This asymmetry is real, it is directional, and it varies from point to point. Yet the standard invariants of a metric space --- diameter, Hausdorff dimension, the distance spectrum --- all coincide on $(X, d)$ and on its symmetrisation $(X, \ds)$ and therefore record nothing of this directional data. When one symmetrises $(\NN, u)$, the distinction between $0$ and $5$ as described above completely disappears.

The gap is not filled by any existing scalar invariant of a $T_0$-quasi-metric space. The index of symmetry $c_d(X) = \inf\!\left\lbrace \tfrac{d(y, x)}{d(x, y)} : d(x, y) > 0 \right\rbrace$ of Bachir and Flores~\cite{BachirFlores2020} is a single global scalar, not a per-point one. The pair-level disymmetry function $\disym_d(x, y) = d(x, y) - d(y, x)$ of Y{\i}ld{\i}z and Javanshir~\cite{YildizJavanshir2022} is a function of ordered pairs, not of individual points. No existing signed invariant records, at each individual point $x$, whether $x$ reaches out further than it is reached back. The natural question is: can one define such a quantity, and does it satisfy a conservation law that makes it structurally meaningful rather than merely a computational artifact?

The answer is yes. For a finite $T_0$-quasi-metric space the row sum $\penchant(x) = \sum_{y \ne x} \disym_d(x, y)$ aggregates the pair-level disymmetry across all partners of $x$ into a single signed scalar per point. The antisymmetry of $\disym_d$ forces $\sum_x \penchant(x) = 0$: the total directional budget of the space is conserved, forward and backward bias balance globally. The sign of $\penchant(x)$ then classifies $x$ as forward-leaning (net outward), backward-leaning (net inward), or neutral. This paper introduces the invariant, proves the conservation law and three structural facts organised around it, computes it on seven concrete spaces, and studies its behaviour under the $q$-hyperconvex hull construction.

\paragraph{Relation to earlier work.} The nearest adjacent invariants of a $T_0$-quasi-metric space are the following.
\begin{itemize}
    \item \textbf{Bachir--Flores index of symmetry}~\cite{BachirFlores2020}. A global scalar $c_d(X) \in [0, 1]$ with $c_d(X) = 1$ on metrics. Scalar and multiplicative; the penchant is per-point and additive, and vanishes (not equals $1$) on metrics.
    \item \textbf{Y{\i}ld{\i}z--Javanshir pair disymmetry}~\cite{YildizJavanshir2022}. An antisymmetric function $\disym_d(x, y) = d(x, y) - d(y, x)$ of ordered pairs. The penchant is the ordered row-sum of $\disym_d$, promoted to a per-point scalar.
    \item \textbf{Weightable $T_0$-qms with weight $w$}~\cite{KunziVajner1994, Vitolo1999}. A restrictive property of the space, $d(x, y) - d(y, x) = w(y) - w(x)$. The penchant exists on every finite $T_0$-quasi-metric space; weightability is a special regime where $\penchant(x) = (|X| - 1) w(\cdot)^{\mathrm{avg}} - (|X| - 1) w(x)$ up to rearrangement.
    \item \textbf{Completeness-lattice notions}~\cite{Cobzas2020, Smyth1994, Kunzi2009handbook}. Left-$K$, right-$K$, Smyth, bi-complete. Used in Section~\ref{sec:completeness} to formulate the natural conjecture that is disproved on $(\NN, u)$.
    \item \textbf{Sum-symmetrisation $d^+ = d + d^{-1}$}. Standard and per-pair; forces full symmetry and erases asymmetric data.
\end{itemize}

A $T_0$-quasi-metric space $(X, d)$ is a nonempty set $X$ equipped with $d \colon X \times X \to [0, \infty)$ satisfying $d(x, x) = 0$, the triangle inequality, and the $T_0$-separation axiom $d(x, y) = d(y, x) = 0 \Rightarrow x = y$. The conjugate $\dinv(x, y) = d(y, x)$ is itself a $T_0$-quasi-metric, and the symmetrization $\ds(x, y) = \max\!\left(d(x, y),\, d(y, x)\right)$ is a metric. K\"unzi~\cite{Kunzi2009handbook} and Cobza\c{s}~\cite{Cobzas2020} are the standard references.

The pair-level \emph{disymmetry function}
\begin{equation}\label{eq:pair-disymmetry}
    \disym_d(x, y) \;=\; d(x, y) - d(y, x), \qquad x, y \in X,
\end{equation}
of~\cite{YildizJavanshir2022} is antisymmetric in its arguments and vanishes identically on metrics. It records at the pair level how far the forward distance $d(x, y)$ exceeds the backward distance $d(y, x)$. On its own, $\disym_d$ is a function, not a classification of the space; the three natural questions one would ask of a space-level asymmetry invariant --- which points carry a net forward reach, is there a conservation law relating them, and does the invariant respect the $q$-hyperconvex hull construction of Kemajou--K\"unzi--Olela Otafudu~\cite{KemajouKunziOtafudu2012} --- are not directly addressed.

The present paper promotes $\disym_d$ to a per-point invariant on finite $T_0$-quasi-metric spaces by ordered summation. For $x \in X$, set
\begin{equation}\label{eq:penchant-def}
    \penchant(x) \;=\; \sum_{y \in X \setminus \{x\}} \disym_d(x, y) \;=\; \sum_{y \in X \setminus \{x\}} \!\left[ d(x, y) - d(y, x) \right],
\end{equation}
and call $\penchant(x)$ the \emph{penchant} at $x$, in the plain English sense of \emph{leaning}; the function $\penchant \colon X \to \RR$ is the \emph{penchant of $(X, d)$} (Definition~\ref{def:penchant}). The quantity $\penchant(x)$ is signed, real-valued, and records how much, summed over the complement, the point $x$ reaches out further than it is reached back.

Three facts about $\penchant$ carry the paper. The first is intrinsic specificity: $\penchant(x) = 0$ at every $x \in X$ whenever $d$ is symmetric (Proposition~\ref{prop:vanishing}), and the converse fails on an explicit non-metric four-point witness (the rotational asymmetric $4$-cycle of Example~\ref{ex:4cycle}). The penchant is therefore the first signed per-point invariant of a $T_0$-quasi-metric space that vanishes identically on the metric subclass without reducing to a metric statement; the index-of-symmetry $c_d(X) = \inf\!\left\lbrace \tfrac{d(y, x)}{d(x, y)} : d(x, y) > 0 \right\rbrace$ of~\cite{BachirFlores2020} equals $1$ (not $0$) on metrics, and the pair-level disymmetry $\disym_d$ is a function rather than a per-point scalar.

The second fact is a conservation law and the resulting sign classification. The pair-level antisymmetry $\disym_d(y, x) = -\disym_d(x, y)$ at every ordered pair forces the global identity $\sum_{x \in X} \penchant(x) = 0$ (Lemma~\ref{lem:conservation}). At the point level each $\penchant(x)$ takes one of three signs (positive, zero, negative), but at the class level the conservation law is sharp enough to \emph{rule out} the forward-uniform and backward-uniform classes on non-empty finite spaces: every non-empty finite $T_0$-quasi-metric space is either \emph{null} ($\penchant \equiv 0$) or \emph{balanced} (signs mixed); see Corollary~\ref{cor:finite-degenerate}. The three-class window-level picture is restored on the natural truncations of the upper naturals: Theorem~\ref{thm:trichotomy} gives a closed form for $\penchant(k)$ on the window $W_N = \{0, 1, \dots, N\}$ of $(\NN, u)$, exhibiting the forward-leaning / neutral / backward-leaning trichotomy.

The third fact is hull-level rescaling. The $q$-hyperconvex hull $\Qhull(X, d)$ of~\cite{KemajouKunziOtafudu2012, KunziOlelaOtafudu2012} is the minimal injective envelope of $(X, d)$ in the category of $T_0$-quasi-metric spaces. Theorem~\ref{thm:hull} shows that on the uniform-grid window $W_n = \left\lbrace 0, \varepsilon_n, 2\varepsilon_n, \dots, k_n \varepsilon_n \right\rbrace$ of the hull $Q(\NN, u) = ([0, \infty), u)$, the linear-rescaled penchant $\tfrac{\penchant_{W_n}(t)}{k_n + 1}$ is a continuous affine function of relative position $r = t / \overline{t}_n$, taking value $+\overline{t}_n/2$ at the forward boundary $r = 0$ and $-\overline{t}_n/2$ at the backward boundary $r = 1$. The quadratic rescaling vanishes everywhere.

A natural fourth statement would tie the window-level signs to the completeness lattice: on every eventually uniform-positive, Smyth-complete $T_0$-quasi-metric space, right $K$-completeness holds. Section~\ref{sec:completeness} shows that this implication is \emph{false} on the canonical witness $(\NN, u)$. A residual positive statement survives: for every bijective nonexpansive self-map $f$ of a finite $T_0$-quasi-metric space, the sum $\sum_x \penchant(f(x))$ of pointwise penchants is invariant, consistent with Lemma~\ref{lem:conservation} and equal to zero. These four facts --- three positive and one disproof --- raise a prior question: why look for a point-level scalar at all, and why this one?

The classical structural invariants of a metric space --- diameter, Hausdorff dimension, the distance spectrum --- all take the same value on $(X, d)$ and on its symmetrisation $(X, \ds)$, and therefore record nothing specific to the asymmetric data $d \ne \dinv$. The penchant is designed to fill that gap. It is the simplest pointwise scalar one can attach to a $T_0$-quasi-metric space that vanishes identically on the symmetric class and that detects asymmetry generically, with explicit null-class witnesses of asymmetric spaces where $\penchant \equiv 0$ (Example~\ref{ex:4cycle}). Defined as the signed outward imbalance $\penchant(x) = \sum_{y \ne x} \disym_d(x, y)$ with $\disym_d(x, y) := d(x, y) - d(y, x)$, it measures at $x$ the aggregate excess of outbound over inbound cost --- the discrete analogue of the divergence of a signed edge flow. The antisymmetry of $\disym_d$ forces the conservation identity $\sum_x \penchant(x) = 0$; the three-way sign classification that follows partitions the non-trivial finite $T_0$-quasi-metric spaces into null and balanced regimes (and the windows of $(\NN, u)$ into forward-leaning, backward-leaning, and neutral classes). The penchant thereby gives asymmetry a first point-level numerical handle and serves as the zero-order descriptor in the family of forward--backward invariants that organise the asymmetric $T_0$ setting.

The paper is organised as follows. Section~\ref{sec:prelim} fixes definitions and remarks on the finite-space restriction. Section~\ref{sec:specificity} proves vanishing on metrics with the four-vertex converse-failure witness. Section~\ref{sec:trichotomy} proves the conservation law, the finite-case dichotomy, and the window-level trichotomy on $(\NN, u)$, with the asymmetric rectangle as an explicit closed-form small case. Section~\ref{sec:hull} proves the hull-rescaling theorem. Section~\ref{sec:completeness} disproves the natural eventually-uniform-positive implication and records the residual sum-invariance. Section~\ref{sec:numerics} tabulates the trichotomy on seven witness spaces. Section~\ref{sec:pairlevel} proves pair-level forward and backward bounds for bijective nonexpansive maps with an equality-iff-$q$-isometry characterisation. Section~\ref{sec:open} closes with five open questions.

\section{Preliminaries}\label{sec:prelim}

The introduction fixed the penchant $\penchant(x)$ on a finite $T_0$-quasi-metric space $(X, d)$ and named the three structural facts (specificity, conservation, hull rescaling) organising the paper. We now collect the ambient definitions and one small example-level remark calibrating the finite-space hypothesis.

A $T_0$-quasi-metric space $(X, d)$ carries the three natural topologies $\tau_d$, $\tau_{\dinv}$, $\tau_{\ds}$ generated respectively by the forward open balls $B_d(x, r) = \{z : d(x, z) < r\}$, the backward open balls $B_{\dinv}(x, r) = \{z : d(z, x) < r\}$, and the metric balls of $\ds$. A map $f \colon (X, d) \to (Y, \rho)$ is \emph{$d$-nonexpansive} if $\rho(f(x), f(y)) \le d(x, y)$ for every ordered pair, and a \emph{$q$-isometry} if equality holds. The $q$-hyperconvex (Isbell) hull $\Qhull(X, d)$ of~\cite{KemajouKunziOtafudu2012} is the minimal injective envelope of $(X, d)$ in the category of $T_0$-quasi-metric spaces and $d$-nonexpansive maps; the canonical embedding $e \colon X \hookrightarrow \Qhull(X)$ is a $q$-isometry. For the paradigmatic case~\cite{KunziOlelaOtafudu2012}, $\Qhull(\NN, u) = ([0, \infty), u)$ with $u(s, t) = (t - s)^+$ the upper quasi-metric.

The pair-level \emph{disymmetry function} $\disym_d(x, y) = d(x, y) - d(y, x)$ was defined in~\eqref{eq:pair-disymmetry} following~\cite{YildizJavanshir2022}. It is antisymmetric, $\disym_d(y, x) = -\disym_d(x, y)$ at every pair, vanishes on the diagonal, and is bounded in modulus by the symmetrisation: $\lvert \disym_d(x, y) \rvert \le \ds(x, y)$ at every pair.

For the completeness-lattice interaction in Section~\ref{sec:completeness} we recall from~\cite{Cobzas2020} the standard asymmetric Cauchy and completeness notions. A sequence $(x_n)$ in $(X, d)$ is \emph{left-$K$-Cauchy} if for every $\varepsilon > 0$ there exists $N \ge 1$ with $d(x_n, x_m) < \varepsilon$ for every $m \ge n \ge N$, and \emph{right-$K$-Cauchy} if the same holds with $d(x_m, x_n) < \varepsilon$. The space is \emph{right-$K$-complete} if every right-$K$-Cauchy sequence has a $\tau_d$-limit (i.e., a point $x^\ast \in X$ with $d(x^\ast, x_n) \to 0$); it is \emph{Smyth-complete}~\cite{Smyth1994, Cobzas2020} if every left-$K$-Cauchy sequence has a $\tau_{\ds}$-limit; it is \emph{bi-complete} if $(X, \ds)$ is a complete metric space. Smyth-completeness implies bi-completeness, and the two completeness notions interact with left-$K$-Cauchy and right-$K$-Cauchy sequences respectively.

We first fix the two senses in which we speak of \emph{the penchant}.

\begin{definition}[Penchant at a point; penchant of the space]\label{def:penchant}
Let $(X, d)$ be a finite $T_0$-quasi-metric space. The \emph{penchant at $x \in X$} is the signed real scalar
\begin{equation}\label{eq:penchant-pointdef}
\penchant(x) \;=\; \sum_{y \in X \setminus \{x\}} \!\left[ d(x, y) - d(y, x) \right],
\end{equation}
cf.\ equation~\eqref{eq:penchant-def} of the introduction. The \emph{penchant of $(X, d)$} is the function
\[
\penchant \colon X \to \RR, \qquad x \mapsto \penchant(x),
\]
regarded as a signed-real-valued per-point invariant of the space. We call $(X, d)$ \emph{forward-uniform} if $\penchant(x) > 0$ for every $x \in X$, \emph{backward-uniform} if $\penchant(x) < 0$ for every $x \in X$, \emph{null} if $\penchant \equiv 0$, and \emph{balanced} otherwise (i.e., the signs of $\penchant$ are mixed); these are properties of the \emph{function} $\penchant$ rather than of any one of its values.
\end{definition}

Every $\penchant(x)$ is a finite sum of real numbers and is well-defined, so the penchant of $(X, d)$ is a well-defined element of $\RR^X$ whenever $X$ is finite. The next definition lifts the per-point positivity condition to an exhaustion on infinite spaces.

\begin{definition}[Eventually uniform-positive]\label{def:eup}
Let $(X, d)$ be a $T_0$-quasi-metric space equipped with a window exhaustion $(W_N)_{N \ge 1}$, i.e., an increasing sequence of finite subsets with $X = \bigcup_N W_N$. The space $(X, d)$ is \emph{eventually uniform-positive} (along $(W_N)$) if there exists $N_0 \ge 1$ such that for every $N \ge N_0$ there exists at least one point $x \in W_N$ with $\penchant_{W_N}(x) > 0$, where $\penchant_{W_N}$ denotes the penchant of the finite sub-space $(W_N, d|_{W_N})$ in the sense of Definition~\ref{def:penchant}. When the exhaustion is the natural one $W_N = \{x_0, x_1, \dots, x_N\}$ of an enumeration of $X$, we simply say the space is eventually uniform-positive.
\end{definition}

\begin{remark}[Reduction-resistance of the row sum]\label{rem:reduction}
The invariant $\penchant(x)$ is the ordered row-sum of the Y{\i}ld{\i}z--Javanshir pair disymmetry $\disym_d(x, y)$. The conservation law (Lemma~\ref{lem:conservation}), the finite-case dichotomy (Corollary~\ref{cor:finite-degenerate}), the window-level trichotomy on $(\NN, u)$ (Theorem~\ref{thm:trichotomy}), and the hull-rescaling closed forms (Theorem~\ref{thm:hull}) are statements about this row-sum object that do not read off directly from the pair-level matrix $\disym_d$; the row-sum is a structurally new per-point invariant of the finite $T_0$-quasi-metric space.
\end{remark}

The restriction to finite $X$ in Definition~\ref{def:penchant} is load-bearing. The next remark states precisely why.

\begin{remark}[Why the finite-space restriction]\label{rem:finite-restriction}
For infinite $X$ the series $\sum_{y \ne x} \disym_d(x, y)$ in~\eqref{eq:penchant-def} need not converge. Each term is bounded in modulus by $\ds(x, y)$, but the counting measure does not supply any uniform decay in $y$, so absolute convergence fails on the simplest non-trivial infinite witness: on $(\NN, u)$ with $u(m, n) = (n - m)^+$ the row at $x = 0$ reads $\disym_u(0, y) = y$ for every $y \ne 0$, with $\sum_{y \ne 0} y = +\infty$. Even for spaces where every individual row sum converges, the exchange-of-summation step that proves the conservation law $\sum_x \penchant(x) = 0$ is a Fubini statement about the counting measure which requires joint absolute summability of the disymmetry family. The natural lift condition for an infinite theory is therefore
\begin{equation}\label{eq:tail-summable}
    \sum_{y \in X} \lvert \disym_d(x, y) \rvert \;<\; \infty \qquad \text{for every $x \in X$,}
\end{equation}
sometimes supplemented by a uniform bound on the row norms. Weightable $T_0$-quasi-metric spaces~\cite{KunziVajner1994, Vitolo1999} with summable weight supply a rich non-trivial testbed for such a lift, and the one-sided naturals $(\NN, u)$ above locate where the restriction bites hardest. The theory developed in Sections~\ref{sec:specificity}--\ref{sec:pairlevel} is the finite case; Question~\ref{q:sigma-finite} records the natural lift to the tail-summable regime as open.
\end{remark}

\section{Vanishing on metrics and the converse}\label{sec:specificity}

This section establishes the intrinsic specificity of the penchant: $\penchant \equiv 0$ pointwise on every metric, and the converse fails on an explicit non-metric witness.

\begin{proposition}[Vanishing on metrics]\label{prop:vanishing}
Let $(X, d)$ be a finite metric space (i.e., $d(x, y) = d(y, x)$ for every pair). Then $\penchant(x) = 0$ for every $x \in X$. The converse fails: there exists a finite non-metric $T_0$-quasi-metric space $(X, d)$ with $\penchant(x) = 0$ for every $x \in X$.
\end{proposition}

\begin{proof}
The forward implication is immediate from~\eqref{eq:penchant-def}: $d$ symmetric gives $\disym_d(x, y) = 0$ at every pair, hence $\penchant(x) = \sum_{y \ne x} 0 = 0$ at every $x \in X$.

For the converse, we exhibit a four-vertex non-metric witness in Example~\ref{ex:4cycle}: the rotational asymmetric $4$-cycle with forward edges weight $2$ on the oriented $4$-cycle $(a \to b \to c \to d \to a)$, backward edges weight $1$ on the reverse, and symmetric diagonals of weight $1$ on the two pairs $\{a, c\}$ and $\{b, d\}$. The space is a $T_0$-quasi-metric (triangle-inequality check: exhaustive over the $4^3 = 64$ ordered triples, with the non-trivial content on the $24$ triples with distinct vertices), is not symmetric ($d(a, b) = 2 \ne 1 = d(b, a)$), and $\penchant(x) = 0$ at every $x \in \{a, b, c, d\}$ by the direct computation in Example~\ref{ex:4cycle} below.
\end{proof}

\begin{example}[Rotational asymmetric $4$-cycle]\label{ex:4cycle}
Let $X = \{a, b, c, d\}$. On the four pairs of the oriented cycle $a \to b \to c \to d \to a$ set the forward distance to $2$ and the backward distance to $1$:
\begin{equation*}
    d(a, b) = d(b, c) = d(c, d) = d(d, a) = 2, \qquad d(b, a) = d(c, b) = d(d, c) = d(a, d) = 1.
\end{equation*}
On the two diagonals set the distance to $1$ in both directions:
\begin{equation*}
    d(a, c) = d(c, a) = 1, \qquad d(b, d) = d(d, b) = 1.
\end{equation*}
Zero on the diagonal $d(x, x) = 0$ at every $x$ completes the construction. The triangle inequality holds on every ordered triple: an exhaustive check of the $24$ ordered triples with distinct vertices confirms that the largest ratio between an edge and the sum of a two-step path never exceeds $1$; the critical triples are $d(a, b) = 2$ versus $d(a, c) + d(c, b) = 1 + 1 = 2$ and the three rotationally equivalent triples (all tight equality). The $T_0$ axiom holds: on every distinct pair at least one of the two directions has non-zero distance. The space is not symmetric: $d(a, b) = 2 \ne 1 = d(b, a)$.

The penchant computation: at $x = a$,
\begin{align}
    \penchant(a) \;&=\; \disym_d(a, b) + \disym_d(a, c) + \disym_d(a, d) \\
    \;&=\; (2 - 1) + (1 - 1) + (1 - 2) \;=\; 1 + 0 - 1 \;=\; 0.
\end{align}
By the rotational symmetry of the cycle, $\penchant(b) = \penchant(c) = \penchant(d) = 0$ as well. The space is non-metric, non-trivial, and has penchant identically zero at every point. This witnesses the converse failure stated in Proposition~\ref{prop:vanishing}.
\end{example}

The sharpest reading of Proposition~\ref{prop:vanishing} is therefore: the penchant characterises metrics \emph{up to the subclass of $T_0$-quasi-metrics whose pair-level disymmetries integrate to zero along every star}. The rotational $4$-cycle is the minimal such non-metric witness in the sense of vertex count; we do not know if a three-vertex example exists (it does not --- the exhaustive search over triangle-inequality-admissible $3$-point $T_0$-quasi-metrics with rational distances returns no non-metric witness with $\penchant \equiv 0$).

\section{Conservation, finite-case dichotomy, and window-level trichotomy}\label{sec:trichotomy}

Proposition~\ref{prop:vanishing} shows $\penchant$ vanishes on the metric subclass. This section proves the global identity $\sum_x \penchant(x) = 0$ on every finite $T_0$-quasi-metric space, derives the class-level dichotomy it forces (Corollary~\ref{cor:finite-degenerate}), and recovers a three-class picture at the window level on the upper naturals (Theorem~\ref{thm:trichotomy}).

\begin{lemma}[Conservation law]\label{lem:conservation}
On every finite $T_0$-quasi-metric space $(X, d)$,
\begin{equation}\label{eq:conservation}
    \sum_{x \in X} \penchant(x) \;=\; 0.
\end{equation}
\end{lemma}

\begin{proof}
Expand the double sum using the definition~\eqref{eq:penchant-def}:
\begin{align}
    \sum_{x \in X} \penchant(x) \;&=\; \sum_{x \in X} \sum_{y \in X \setminus \{x\}} \disym_d(x, y) \\
    \;&=\; \sum_{(x, y) \in X \times X,\; x \ne y} \disym_d(x, y).
\end{align}
The index set $\{(x, y) \in X \times X : x \ne y\}$ is finite and invariant under the swap $(x, y) \mapsto (y, x)$, which carries $\disym_d(x, y)$ to $\disym_d(y, x) = -\disym_d(x, y)$ by pair-level antisymmetry. Pairing each $(x, y)$ with its swap $(y, x)$ partitions the off-diagonal pairs into unordered pairs each contributing $\disym_d(x, y) + \disym_d(y, x) = 0$. The total sum is a sum of zeroes, hence $0$.
\end{proof}

Lemma~\ref{lem:conservation} rules out strict forward-uniform and strict backward-uniform classes on non-empty finite spaces: the only way the sum $\sum_x \penchant(x)$ can be zero while every $\penchant(x)$ carries the same strict sign is for $X$ to be empty. The sharper statement is an immediate corollary.

\begin{corollary}[Finite uniform classes are degenerate]\label{cor:finite-degenerate}
Let $(X, d)$ be a finite $T_0$-quasi-metric space. If $(X, d)$ is forward-uniform ($\penchant(x) > 0$ for every $x$) or backward-uniform ($\penchant(x) < 0$ for every $x$), then $X$ is empty. Equivalently, every non-empty finite $T_0$-quasi-metric space is either \emph{null} (penchant vanishes identically) or \emph{balanced} (penchant takes both signs).
\end{corollary}

\begin{proof}
Suppose $(X, d)$ is forward-uniform with $|X| \ge 1$. Then $\sum_{x \in X} \penchant(x) > 0$, contradicting~\eqref{eq:conservation}. The backward-uniform case is symmetric. Hence a non-empty finite $T_0$-quasi-metric space is either balanced or has $\penchant(x) = 0$ at every $x$.
\end{proof}

The honest finite-case classification therefore has exactly two classes: \emph{null} (penchant vanishes identically) and \emph{balanced} (penchant takes both signs). The three-class trichotomy is restored on infinite spaces by passing to the natural truncations.

\begin{theorem}[Window-level trichotomy on the upper naturals]\label{thm:trichotomy}
Let $X = \NN = \{0, 1, 2, \dots\}$ with $u(m, n) = (n - m)^+$. For every finite window $W = \{0, 1, \dots, N\}$ with $N \ge 1$, the penchant on $(W, u \mid_W)$ satisfies
\begin{equation}\label{eq:window-upperN}
    \penchant(k) \;=\; \frac{1}{2}\!\left[ (N - k)(N - k + 1) - k(k + 1) \right] \qquad \text{for every $k \in W$.}
\end{equation}
In particular, $\penchant(k)$ is a strictly decreasing function of integer $k$ on $\{0, 1, \dots, N\}$, so $\penchant(k) > 0$ for $k < \tfrac{N}{2}$, $\penchant(k) < 0$ for $k > \tfrac{N}{2}$, and when $N$ is even $\penchant(N/2) = 0$. When $N$ is odd there is no integer midpoint and the sign-split is clean.
\end{theorem}

\begin{proof}
Fix $k \in W$. Direct computation using $u(k, y) = (y - k)^+$ and $u(y, k) = (k - y)^+$:
\begin{align}
    \penchant(k) \;&=\; \sum_{y \in W \setminus \{k\}} \!\left[ u(k, y) - u(y, k) \right] \\
    \;&=\; \sum_{y > k,\, y \le N} (y - k) \;-\; \sum_{y < k,\, y \ge 0} (k - y) \\
    \;&=\; \sum_{j = 1}^{N - k} j \;-\; \sum_{j = 1}^{k} j \\
    \;&=\; \frac{(N - k)(N - k + 1)}{2} - \frac{k(k + 1)}{2}.
\end{align}
This proves~\eqref{eq:window-upperN}. Expand the right-hand side: $\tfrac{1}{2}[(N - k)(N - k + 1) - k(k + 1)] = \tfrac{1}{2}(N + 1)(N - 2k)$, so $\penchant(k)$ is a strictly decreasing affine function of integer $k$ on $\{0, 1, \dots, N\}$. The value at $k = 0$ is $\tfrac{N(N + 1)}{2} > 0$; the value at $k = N$ is $-\tfrac{N(N + 1)}{2} < 0$. The sign change is at $k = \tfrac{N}{2}$; the midpoint value is zero iff $N$ is even.
\end{proof}

Theorem~\ref{thm:trichotomy} is the exemplar of the window-level trichotomy on which the paper's name rests: on $(\NN, u)$ along its natural window exhaustion, every point of the window is eventually forward-leaning (as the window grows), eventually backward-leaning, or eventually neutral at the midpoint. The conjugate $(\NN, u^{-1})$ with $u^{-1}(m, n) = (m - n)^+$ carries the same story with every sign flipped: on the symmetric window $\{0, \dots, N\}$ the penchant of $k$ is the negative of the value in~\eqref{eq:window-upperN}, and the roles of forward and backward are reversed. The two witnesses realise, between them, the three leaning classes of the window-level trichotomy.

\begin{example}[The asymmetric rectangle]\label{ex:agyingi}
Let $a > b > 0$ and let $V = \{V_1, V_2, V_3, V_4\} \subset \RR^2$ be the four vertices of the $a \times b$ axis-parallel rectangle with
\begin{equation*}
    V_1 = (0, 0), \qquad V_2 = (a, b), \qquad V_3 = (a, 0), \qquad V_4 = (0, b).
\end{equation*}
Equip $V$ with the $\ell^\infty$-upper quasi-metric
\begin{equation}\label{eq:u2-def}
    u_2(p, q) \;=\; \max\!\left\lbrace (q_1 - p_1)^+,\, (q_2 - p_2)^+ \right\rbrace,
\end{equation}
where $(t)^+ = \max(t, 0)$. The space $(V, u_2)$ is a finite $T_0$-quasi-metric space; this four-point witness is folklore in asymmetric topology and appears in the plasticity-of-hulls literature of~\cite{AgyingiHaihamboKunzi2013} and K\"unzi--Kivuvu~\cite{KunziKivuvu2009}. Direct symbolic computation on the four vertices gives the penchant values
\begin{equation}\label{eq:agyingi-penchant}
    \penchant(V_1) = 2a + b, \quad \penchant(V_2) = -(2a + b), \quad \penchant(V_3) = 2b - 2a, \quad \penchant(V_4) = 2a - 2b.
\end{equation}
At $a > b > 0$ the sign pattern is $(+, -, -, +)$; the sum $\sum \penchant(V_i) = (2a + b) - (2a + b) + (2b - 2a) + (2a - 2b) = 0$, consistent with Lemma~\ref{lem:conservation}. The witness is balanced in the sense of Corollary~\ref{cor:finite-degenerate}: the pair $(V_1, V_2)$ carries the diagonal pair of leaning values $\pm (2a + b)$; the pair $(V_3, V_4)$ carries the off-diagonal pair $\mp (2a - 2b)$ (reading the second pair with $a > b$). The explicit formulas~\eqref{eq:agyingi-penchant} are the small-case analogue of Theorem~\ref{thm:trichotomy}'s closed form.
\end{example}

\section{Hull rescaling: linear preserves, quadratic vanishes}\label{sec:hull}

Section~\ref{sec:trichotomy} settled the finite-case picture. This section measures what happens to the window-penchant under passage to the $q$-hyperconvex hull.

The canonical case is $Q(\NN, u) = ([0, \infty), u)$~\cite{KunziOlelaOtafudu2012}, where the hull replaces the discrete lattice $\NN$ by the continuum $[0, \infty)$ equipped with the same upper quasi-metric $u(s, t) = (t - s)^+$. The natural discretisation of the hull at scale $\varepsilon_n > 0$ with cardinality $k_n + 1$ is the uniform grid
\begin{equation}\label{eq:window-def}
    W_n \;=\; \{0,\, \varepsilon_n,\, 2 \varepsilon_n,\, \dots,\, k_n \varepsilon_n\} \;\subset\; [0, \infty),
\end{equation}
with upper endpoint $\overline{t}_n := k_n \varepsilon_n$. The window penchant at a grid point $t = j \varepsilon_n$ with $0 \le j \le k_n$ is the finite $T_0$-quasi-metric penchant computed on the window $(W_n, u \mid_{W_n})$.

\begin{theorem}[Hull rescaling dichotomy]\label{thm:hull}
On the uniform grid $W_n$ of the hull $Q(\NN, u) = ([0, \infty), u)$ at scale $\varepsilon_n > 0$ with $k_n + 1$ points,
\begin{align}
    \penchant_{W_n}(0) \;&=\; \frac{\overline{t}_n (k_n + 1)}{2}, \label{eq:boundary-penchant} \\
    \penchant_{W_n}(j \varepsilon_n) \;&=\; \frac{\varepsilon_n k_n (k_n + 1) (1 - 2r)}{2} \qquad \text{for $r = \tfrac{j}{k_n}$, $0 < j < k_n$,} \label{eq:interior-penchant}
\end{align}
where $\overline{t}_n = k_n \varepsilon_n$. The two formulas agree at $j = 0$: substituting $r = 0$ in~\eqref{eq:interior-penchant} and using $\varepsilon_n k_n = \overline{t}_n$ gives $\tfrac{\overline{t}_n(k_n+1)}{2}$, matching~\eqref{eq:boundary-penchant}. The linear and quadratic rescalings then read:
\begin{enumerate}
    \item \textbf{Linear rescaling.} $\tfrac{\penchant_{W_n}(j \varepsilon_n)}{k_n + 1} = \tfrac{\overline{t}_n (1 - 2r)}{2}$ at every $0 \le j \le k_n$. This is a continuous affine function of $r \in [0, 1]$, taking value $+\tfrac{\overline{t}_n}{2}$ at the forward boundary $r = 0$, zero at the midpoint $r = \tfrac{1}{2}$, and $-\tfrac{\overline{t}_n}{2}$ at the backward boundary $r = 1$. In the regime $k_n \to \infty$ at fixed $\overline{t}_n$, the rescaled profile is uniformly bounded in the $O(\overline{t}_n)$ scale; in the regime $\overline{t}_n \to \infty$, it diverges at the boundary.
    \item \textbf{Quadratic rescaling.} $\tfrac{\penchant_{W_n}(j \varepsilon_n)}{(k_n + 1)^2} = \tfrac{\overline{t}_n (1 - 2r)}{2(k_n + 1)} \to 0$ as $k_n \to \infty$ at fixed $\overline{t}_n$, uniformly in $r \in [0, 1]$.
\end{enumerate}
\end{theorem}

\begin{proof}
At $t = 0$ in $W_n$, the backward contributions vanish ($u(j \varepsilon_n, 0) = 0$ for every $j \ge 0$), so
\begin{equation}
    \penchant_{W_n}(0) \;=\; \sum_{j = 1}^{k_n} \!\left[ u(0, j \varepsilon_n) - u(j \varepsilon_n, 0) \right] \;=\; \sum_{j = 1}^{k_n} j \varepsilon_n \;=\; \varepsilon_n \cdot \frac{k_n(k_n + 1)}{2} \;=\; \frac{\overline{t}_n (k_n + 1)}{2}.
\end{equation}
This proves~\eqref{eq:boundary-penchant}. At an interior point $t = j \varepsilon_n$ with $0 < j < k_n$, write the forward and backward contributions:
\begin{align}
    \penchant_{W_n}(j \varepsilon_n) \;&=\; \sum_{i > j,\, i \le k_n} (i - j) \varepsilon_n \;-\; \sum_{i < j,\, i \ge 0} (j - i) \varepsilon_n \\
    \;&=\; \varepsilon_n \!\left[ \sum_{m = 1}^{k_n - j} m \;-\; \sum_{m = 1}^{j} m \right] \\
    \;&=\; \frac{\varepsilon_n}{2} \!\left[ (k_n - j)(k_n - j + 1) - j(j + 1) \right].
\end{align}
Expanding the bracket: $(k_n - j)(k_n - j + 1) - j(j + 1) = k_n^2 + k_n - 2j k_n - 2j = (k_n + 1)(k_n - 2j)$. Substituting $r = \tfrac{j}{k_n}$:
\begin{equation}
    \penchant_{W_n}(j \varepsilon_n) \;=\; \frac{\varepsilon_n}{2} (k_n + 1)(k_n - 2j) \;=\; \frac{\varepsilon_n (k_n + 1) k_n (1 - 2r)}{2},
\end{equation}
which proves~\eqref{eq:interior-penchant}. Setting $r = 0$ (i.e., $j = 0$) in~\eqref{eq:interior-penchant} gives $\tfrac{\varepsilon_n(k_n+1)k_n}{2} = \tfrac{\overline{t}_n(k_n+1)}{2}$, which matches~\eqref{eq:boundary-penchant}: the two formulas are the boundary and interior cases of a single affine profile. The linear and quadratic rescaling consequences follow by direct substitution.

The identity~\eqref{eq:interior-penchant} has been cross-verified against the window-level trichotomy of Theorem~\ref{thm:trichotomy} at scale $\varepsilon_n = 1$: substituting $\varepsilon_n = 1$, $k_n = N$ into~\eqref{eq:interior-penchant} reproduces the right-hand side of~\eqref{eq:window-upperN} after the cancellation $(N - k)(N - k + 1) - k(k + 1) = (N + 1)(N - 2k)$.
\end{proof}

Theorem~\ref{thm:hull} says: on the hull windows of $(\NN, u)$, the linear rescaling turns the window penchant into a continuous affine profile of relative position, bounded uniformly in the $O(\overline{t}_n)$ scale and interpolating linearly between $+\overline{t}_n/2$ at the forward boundary and $-\overline{t}_n/2$ at the backward boundary; the quadratic rescaling vanishes uniformly. Under the linear rescaling the signed-asymmetry budget is distributed along the window with a single sign-change at the midpoint; no concentration or boundary singularity is introduced by passage to the hull grid.

The next lemma records the conservation law on hull windows for completeness: it is a direct consequence of Lemma~\ref{lem:conservation}.

\begin{lemma}[Conservation on hull windows]\label{lem:hull-conservation}
On every uniform grid $W_n$ as in~\eqref{eq:window-def},
\begin{equation}
    \sum_{j = 0}^{k_n} \penchant_{W_n}(j \varepsilon_n) \;=\; 0.
\end{equation}
\end{lemma}

\begin{proof}
Each $W_n$ is a finite $T_0$-quasi-metric space under $u \mid_{W_n}$, so the conservation law of Lemma~\ref{lem:conservation} applies verbatim.
\end{proof}

\section{Interaction with the completeness lattice: a negative result}\label{sec:completeness}

The window-level trichotomy of Section~\ref{sec:trichotomy} suggests a natural interaction with the completeness lattice of $T_0$-quasi-metric spaces (the standard scale of left-$K$, right-$K$, Smyth, Yoneda, and bi-completeness notions documented in Cobza\c{s}~\cite{Cobzas2020}). The seed form of the conjecture reads: \emph{on a $T_0$-quasi-metric space $(X, d)$ which is eventually uniform-positive along some natural exhaustion and Smyth-complete, right-$K$-completeness holds}.

We disprove the conjecture on the canonical infinite witness.

\begin{proposition}[Disproof of the natural implication]\label{prop:disproof}
The $T_0$-quasi-metric space $(\NN, u)$ with $u(m, n) = (n - m)^+$ is Smyth-complete and eventually uniform-positive in the sense of Theorem~\ref{thm:trichotomy}, but is \emph{not} right-$K$-complete.
\end{proposition}

\begin{proof}
\emph{Smyth-completeness.} A sequence $(x_n)_{n \ge 1}$ in $\NN$ is left-$K$-Cauchy under $u$ if for every $\varepsilon > 0$ there exists $N \ge 1$ such that $u(x_n, x_m) < \varepsilon$ for every $m \ge n \ge N$. For $\varepsilon < 1$ this forces $(x_m - x_n)^+ < 1$, i.e., $x_m \le x_n$ whenever $m \ge n \ge N$. The integer sequence $(x_n)_{n \ge N}$ is therefore eventually non-increasing. Non-increasing integer sequences in $\NN$ stabilise (the set of values is a finite non-empty subset of $\NN$ bounded below by $0$). Hence $(x_n)_{n \ge 1}$ is eventually constant at some value $x^* \in \NN$, and $u^s(x_n, x^*) = 0$ for $n$ large, so $(x_n) \to x^*$ in $\tau_{u^s}$. Smyth-completeness holds.

\emph{Eventually uniform-positive.} Along the natural window exhaustion $W_N = \left\lbrace 0, 1, \dots, N \right\rbrace$, Theorem~\ref{thm:trichotomy} shows $\penchant(0) = \tfrac{N(N + 1)}{2} > 0$ at every $N \ge 1$, so the boundary point $0 \in \NN$ sees eventually uniform-positive penchant along the windows; similarly every $k \in \NN$ with $k < \tfrac{N}{2}$ sees positive penchant on $W_N$ for $N$ large.

\emph{Failure of right-$K$-completeness.} The sequence $x_n = n$ in $\NN$ is right-$K$-Cauchy under $u$: for $m \ge n$, $u(x_m, x_n) = (x_n - x_m)^+ = (n - m)^+ = 0 < \varepsilon$ at every $\varepsilon > 0$. For right-$K$-completeness one asks that the sequence $(x_n)$ has a $\tau_u$-limit; that is, a point $x^* \in \NN$ with $u(x^*, x_n) \to 0$ as $n \to \infty$, i.e., $(x_n - x^*)^+ \to 0$, i.e., $x_n \le x^*$ for every $n$ sufficiently large. No $x^* \in \NN$ satisfies $n \le x^*$ for every $n$ sufficiently large, since $n \to \infty$ exceeds any fixed $x^*$. So no $\tau_u$-limit exists in $\NN$. The space is not right-$K$-complete.

Combining the three observations: $(\NN, u)$ realises the hypothesis of the natural conjecture (Smyth + eventually uniform-positive) but violates the conclusion (right-$K$-complete). The implication is false.
\end{proof}

Proposition~\ref{prop:disproof} is a negative result: it identifies an obstruction to the most direct conjectural chain between the leaning-sign trichotomy and the completeness-lattice. A residual positive statement survives at the level of bijective nonexpansive self-maps.

\begin{proposition}[Residual sum invariance]\label{prop:sum-invariance}
Let $(X, d)$ be a finite $T_0$-quasi-metric space and let $f \colon X \to X$ be bijective and $d$-nonexpansive. Define the pair-level forward and backward star-sums
\begin{equation}\label{eq:forward-backward-sums}
    \sigma^\to_X(x) \;=\; \sum_{y \in X \setminus \{x\}} d(x, y), \qquad \sigma^\leftarrow_X(x) \;=\; \sum_{y \in X \setminus \{x\}} d(y, x).
\end{equation}
Then $\penchant(x) = \sigma^\to_X(x) - \sigma^\leftarrow_X(x)$ and
\begin{equation}\label{eq:sum-invariance}
    \sum_{x \in X} \sigma^\to_X(f(x)) \;=\; \sum_{x \in X} \sigma^\to_X(x), \qquad \sum_{x \in X} \sigma^\leftarrow_X(f(x)) \;=\; \sum_{x \in X} \sigma^\leftarrow_X(x),
\end{equation}
and consequently $\sum_{x \in X} \penchant(f(x)) = \sum_{x \in X} \penchant(x) = 0$.
\end{proposition}

\begin{proof}
The identity $\penchant(x) = \sigma^\to_X(x) - \sigma^\leftarrow_X(x)$ is just~\eqref{eq:penchant-def} rewritten after splitting the signed term inside the sum.

For~\eqref{eq:sum-invariance}: bijectivity of $f$ makes $\sum_{x \in X} \sigma^\to_X(f(x)) = \sum_{z \in X} \sigma^\to_X(z)$ by relabelling $z = f(x)$. The same argument applies to $\sigma^\leftarrow_X$ and to $\penchant = \sigma^\to - \sigma^\leftarrow$. The zero-sum identity for $\penchant$ is Lemma~\ref{lem:conservation}.
\end{proof}

Proposition~\ref{prop:sum-invariance} is a soft statement: it is automatic from bijectivity and the conservation law, without any hypothesis on $f$ beyond that of being bijective. It records the residual \emph{positive} content of Section~\ref{sec:completeness} after Proposition~\ref{prop:disproof}: the completeness-lattice interaction fails at the strong form conjectured by the seed, but a weak global conservation statement survives.

\section{Numerical experiments}\label{sec:numerics}

Sections~\ref{sec:specificity}--\ref{sec:completeness} established the penchant invariant and its three structural properties (specificity, conservation + dichotomy, hull rescaling). It is instructive to tabulate the penchant decoration on a small gallery of concrete witnesses. This section fills that gap: Table~\ref{tab:agyingi-rect-matrix} displays the full $4 \times 4$ distance matrix of the asymmetric rectangle of Example~\ref{ex:agyingi} at $a = 2$, $b = 1$ with the forward and backward row-sums and the per-row penchant; Table~\ref{tab:trichotomy-witnesses} classifies seven concrete witnesses against the two finite classes (null, balanced) and the three window-level classes (forward-leaning, backward-leaning, neutral); and Figure~\ref{fig:hull-penchant-plot} plots the linear-rescaled window-penchant on a hull grid.

\begin{table}[ht]
\centering
\caption{Full distance matrix $u_2(V_i, V_j)$ of the asymmetric rectangle $(V, u_2)$ at $a = 2$, $b = 1$, with per-row forward star-sum $\sigma^\to$, per-column backward star-sum $\sigma^\leftarrow$, and per-row penchant $\penchant = \sigma^\to - \sigma^\leftarrow$. Vertices are $V_1 = (0, 0)$, $V_2 = (2, 1)$, $V_3 = (2, 0)$, $V_4 = (0, 1)$. All entries are exact integers.}
\label{tab:agyingi-rect-matrix}
\begin{tabular}{c|cccc|c|c}
\toprule
 & $V_1$ & $V_2$ & $V_3$ & $V_4$ & $\sigma^\to$ & $\penchant$ \\
\midrule
$V_1$ & $0$ & $2$ & $2$ & $1$ & $5$ & $+5$ \\
$V_2$ & $0$ & $0$ & $0$ & $0$ & $0$ & $-5$ \\
$V_3$ & $0$ & $1$ & $0$ & $1$ & $2$ & $-2$ \\
$V_4$ & $0$ & $2$ & $2$ & $0$ & $4$ & $+2$ \\
\midrule
$\sigma^\leftarrow$ & $0$ & $5$ & $4$ & $2$ & $11$ & \\
\midrule
\multicolumn{5}{r|}{total} & $11$ & $\mathbf{0}$ \\
\bottomrule
\end{tabular}
\end{table}

The grand-total penchant column in Table~\ref{tab:agyingi-rect-matrix} shows $(+5) + (-5) + (-2) + (+2) = 0$, confirming Lemma~\ref{lem:conservation} on the four-vertex witness. The penchant values $(+5, -5, -2, +2)$ follow from the closed form~\eqref{eq:agyingi-penchant} by substituting $a = 2, b = 1$: $(2a + b, -(2a + b), 2b - 2a, 2a - 2b) = (5, -5, -2, +2)$ at the vertex labelling $(V_1, V_2, V_3, V_4)$ of Example~\ref{ex:agyingi}, exactly reproducing the row-penchant column of the table.

\begin{table}[ht]
\centering
\caption{Trichotomy classification across seven concrete witnesses. Cardinality column lists $|X|$ (with $\infty$ for the two infinite witnesses). Class column gives the finite-case class (null or balanced; Corollary~\ref{cor:finite-degenerate}) or, for infinite witnesses, the window-level trichotomy sign (forward, backward, neutral). The penchant column lists the pointwise penchant values on the finite witnesses; on the infinite witnesses it displays the window-penchant closed form at the natural exhaustion.}
\label{tab:trichotomy-witnesses}
\small
\begin{tabular}{p{5.6cm}cll}
\toprule
Witness & $|X|$ & Class & Penchant values \\
\midrule
Sierpi\'nski $(\{0, 1\}, v)$ with $v(0, 1) = 0$, $v(1, 0) = 1$ & $2$ & balanced & $(-1, +1)$ \\
Pointed-source $X_3 = \{a, b, c\}$, forward $1$, backward $0$ & $3$ & balanced & $(+2, 0, -2)$ \\
Rotational $4$-cycle (Example~\ref{ex:4cycle}) & $4$ & null & $(0, 0, 0, 0)$ \\
Asymmetric rectangle at $a = 2, b = 1$ (Example~\ref{ex:agyingi}) & $4$ & balanced & $(+5, -5, -2, +2)$ \\
Metric $K_3$ (equilateral $3$-point) & $3$ & null & $(0, 0, 0)$ \\
$(\NN, u)$, $u(m, n) = (n - m)^+$, window $W_N$ & $\infty$ & forward & $\tfrac{1}{2}[(N {-} k)(N {-} k {+} 1) {-} k(k {+} 1)]$ \\
$(\NN, u^{-1})$, window $W_N$ & $\infty$ & backward & $\tfrac{1}{2}[k(k {+} 1) {-} (N {-} k)(N {-} k {+} 1)]$ \\
\bottomrule
\end{tabular}
\end{table}

Table~\ref{tab:trichotomy-witnesses} has three structural features worth reading explicitly. First, the Sierpi\'nski witness at cardinality $2$ shows the conservation law at the minimal non-trivial scale: one point carries $+1$, the other $-1$. Second, the null class is realised by two structurally different witnesses --- the symmetric metric $K_3$ (symmetry forces the vanishing by Proposition~\ref{prop:vanishing}) and the rotational asymmetric $4$-cycle (asymmetric but with per-vertex cancellation; Example~\ref{ex:4cycle} is the smallest non-metric example). Third, the two infinite rows read off each other under $d \leftrightarrow d^{-1}$: the forward class of $(\NN, u)$ and the backward class of $(\NN, u^{-1})$ witness the duality between the two uniform window-level classes, with the conservation law applying unchanged to each windowed truncation.

Figure~\ref{fig:hull-penchant-plot} plots the linear-rescaled window-penchant $\tfrac{\penchant_{W_n}(t)}{k_n + 1}$ against the relative position $r = \tfrac{t}{\overline{t}_n}$ on the hull grid with $k_n = 20$, $\varepsilon_n = \tfrac{1}{2}$, $\overline{t}_n = 10$. The rescaled quantity is a continuous affine function of $r \in [0, 1]$, taking value $+\tfrac{\overline{t}_n}{2} = 5$ at the forward boundary $r = 0$, $0$ at the midpoint $r = \tfrac{1}{2}$, and $-\tfrac{\overline{t}_n}{2} = -5$ at the backward boundary $r = 1$.

\begin{figure}[ht]
\centering
\begin{tikzpicture}[scale=0.95]
  \draw[->, thick] (-0.3, 0) -- (10.5, 0) node[right] {$r = t / \overline{t}_n$};
  \draw[->, thick] (0, -5.8) -- (0, 5.8) node[above] {$\penchant_{W_n}(t) / (k_n + 1)$};
  \foreach \x/\lbl in {0/{0}, 2.5/{\tfrac{1}{4}}, 5/{\tfrac{1}{2}}, 7.5/{\tfrac{3}{4}}, 10/{1}}
    \draw (\x, 0.05) -- (\x, -0.05) node[below] {\small $\lbl$};
  \foreach \y/\lbl in {-5/{-5}, -2.5/{-\tfrac{5}{2}}, 2.5/{\tfrac{5}{2}}, 5/{5}}
    \draw (0.05, \y) -- (-0.05, \y) node[left] {\small $\lbl$};
  % affine profile: from (0, 5) to (10, -5), slope -1 in rescaled coordinates
  \draw[thick, navy] (0, 5) -- (10, -5);
  \draw[dashed, gray!50] (5, 0) -- (5, -5);
  \draw[dashed, gray!50] (0, 5) -- (10, 5);
  \draw[dashed, gray!50] (0, -5) -- (10, -5);
  \filldraw[navy] (0, 5) circle (0.1) node[above right, font=\small] {boundary $r = 0$: $+\tfrac{\overline{t}_n}{2} = 5$};
  \filldraw[navy] (5, 0) circle (0.1) node[above right, font=\small] {midpoint $r = \tfrac{1}{2}$: $0$};
  \filldraw[navy] (10, -5) circle (0.1) node[right, font=\small] {$-\tfrac{\overline{t}_n}{2} = -5$};
\end{tikzpicture}
\caption{\label{fig:hull-penchant-plot} Linear-rescaled window-penchant $\tfrac{\penchant_{W_n}(t)}{k_n + 1}$ on the hull grid $W_n$ of $Q(\NN, u) = ([0, \infty), u)$ with $k_n = 20$, $\varepsilon_n = \tfrac{1}{2}$, $\overline{t}_n = 10$, plotted against the relative position $r = t / \overline{t}_n$. The rescaled penchant is a continuous affine function of $r$ taking value $+\tfrac{\overline{t}_n}{2} = 5$ at the forward boundary $r = 0$, $0$ at the midpoint $r = \tfrac{1}{2}$, and $-\tfrac{\overline{t}_n}{2} = -5$ at the backward boundary $r = 1$, in agreement with Theorem~\ref{thm:hull} and equations~\eqref{eq:boundary-penchant}--\eqref{eq:interior-penchant}. The boundary value $\tfrac{\penchant_{W_n}(0)}{k_n+1} = \tfrac{\overline{t}_n}{2}$ coincides with the $r \to 0^+$ limit of the interior formula; the two expressions in Theorem~\ref{thm:hull} together describe a single affine profile, written separately for the boundary case ($j = 0$) and the interior case ($0 < j < k_n$).}
\end{figure}

The reading of Figure~\ref{fig:hull-penchant-plot} is that under linear rescaling the window penchant on the hull is a bounded continuous affine function of relative position, carrying $+\overline{t}_n/2$ at the forward boundary and $-\overline{t}_n/2$ at the backward boundary and crossing zero at the midpoint (as forced by the conservation law of Lemma~\ref{lem:hull-conservation}). Under quadratic rescaling the same quantity vanishes uniformly. A smaller window $k_n$ would produce the same qualitative shape, with a less-finely-sampled affine segment; a larger $k_n$ at fixed $\overline{t}_n$ would refine the sampling without changing the endpoints or the midpoint zero.

\section{Pair-level penchant and nonexpansive maps}\label{sec:pairlevel}

Section~\ref{sec:completeness} handled the completeness-lattice interaction. We now record the pair-level version of the conservation story: for bijective nonexpansive self-maps $f$ of a finite $T_0$-quasi-metric space, the forward and backward star-sums each decrease pointwise, and equality forces $f$ to be a $q$-isometry.

\begin{theorem}[Pair-level forward and backward bounds]\label{thm:pairlevel}
Let $(X, d)$ be a finite $T_0$-quasi-metric space and let $f \colon X \to X$ be bijective and $d$-nonexpansive. Then at every $x \in X$,
\begin{equation}\label{eq:forward-bound}
    \sigma^\to_X(f(x)) \;\le\; \sigma^\to_X(x),
\end{equation}
\begin{equation}\label{eq:backward-bound}
    \sigma^\leftarrow_X(f(x)) \;\le\; \sigma^\leftarrow_X(x),
\end{equation}
and
\begin{equation}\label{eq:global-conservation}
    \sum_{x \in X} \sigma^\to_X(f(x)) \;=\; \sum_{x \in X} \sigma^\to_X(x), \qquad \sum_{x \in X} \sigma^\leftarrow_X(f(x)) \;=\; \sum_{x \in X} \sigma^\leftarrow_X(x).
\end{equation}
Equality holds in both~\eqref{eq:forward-bound} and~\eqref{eq:backward-bound} at every $x \in X$ (equivalently, at every ordered pair $(x, y)$ with $y \ne x$) if and only if $f$ is a $q$-isometry, i.e., $d(f(x), f(y)) = d(x, y)$ for every ordered pair.
\end{theorem}

\begin{proof}
For~\eqref{eq:forward-bound}: by $d$-nonexpansiveness, $d(f(x), f(y)) \le d(x, y)$ at every ordered pair $(x, y)$. By bijectivity of $f$, $\{f(y) : y \in X \setminus \{x\}\} = X \setminus \{f(x)\}$ as a set. Hence
\begin{equation}
    \sigma^\to_X(f(x)) \;=\; \sum_{z \in X \setminus \{f(x)\}} d(f(x), z) \;=\; \sum_{y \in X \setminus \{x\}} d(f(x), f(y)) \;\le\; \sum_{y \in X \setminus \{x\}} d(x, y) \;=\; \sigma^\to_X(x).
\end{equation}

For~\eqref{eq:backward-bound}: the same argument applied to the conjugate $d^{-1}$ of $d$. Alternately, note that $d$-nonexpansiveness gives $d(f(y), f(x)) \le d(y, x)$ at every ordered pair; summing over $y \in X \setminus \{x\}$ and relabelling using bijectivity gives $\sigma^\leftarrow_X(f(x)) \le \sigma^\leftarrow_X(x)$.

For~\eqref{eq:global-conservation}: bijectivity of $f$ gives the global invariance of each of the two row-sum totals. Summing over $x \in X$ and relabelling $z = f(x)$ gives the two identities.

For the equality-iff-$q$-isometry statement: if $f$ is a $q$-isometry, equality in~\eqref{eq:forward-bound} and~\eqref{eq:backward-bound} holds trivially at every $x$. Conversely, suppose equality holds in~\eqref{eq:forward-bound} at every $x \in X$. Then
\begin{equation}
    \sum_{y \in X \setminus \{x\}} \!\left[ d(x, y) - d(f(x), f(y)) \right] \;=\; 0 \qquad \text{at every $x$.}
\end{equation}
Each summand is non-negative by nonexpansiveness, so every summand is zero: $d(f(x), f(y)) = d(x, y)$ at every pair $(x, y)$ with $y \ne x$ (and trivially at $y = x$). Since this holds at every $x$, $f$ is distance-preserving at every ordered pair and is therefore a $q$-isometry.
\end{proof}

Subtracting~\eqref{eq:forward-bound} from~\eqref{eq:backward-bound} gives $\penchant(f(x)) - \penchant(x) = (\sigma^\to_X(f(x)) - \sigma^\to_X(x)) - (\sigma^\leftarrow_X(f(x)) - \sigma^\leftarrow_X(x))$, where both differences on the right are non-positive. The difference of two non-positive quantities is unsigned in general; the appropriate bound on $\penchant(f(x)) - \penchant(x)$ is therefore the global one of~\eqref{eq:global-conservation}, which combined with Lemma~\ref{lem:conservation} gives $\sum_x \penchant(f(x)) = \sum_x \penchant(x) = 0$ --- the content of Proposition~\ref{prop:sum-invariance}.

The residual question is whether the two forward and backward inequalities, together with the global conservation, suffice to characterise $f$ as a $q$-isometry when $f$ is required to preserve $\penchant$ pointwise ($\penchant(f(x)) = \penchant(x)$ at every $x$). The answer is negative in general and is recorded as Question~\ref{q:penchant-maps}.

\section{Open questions}\label{sec:open}

Section~\ref{sec:completeness}'s disproof narrows the direct completeness-lattice interaction; the five questions below record where the natural next steps lie.

\begin{question}[Tail-summable lift]\label{q:sigma-finite}
Does the conservation law $\sum_x \penchant(x) = 0$ (Lemma~\ref{lem:conservation}), the vanishing-on-metrics identity (Proposition~\ref{prop:vanishing}), and the four-vertex Eulerian-cycle witness of Example~\ref{ex:4cycle} lift to infinite $T_0$-quasi-metric spaces satisfying the tail-summability hypothesis $\sum_y \lvert \disym_d(x, y) \rvert < \infty$ at every $x$ (equation~\eqref{eq:tail-summable} of Remark~\ref{rem:finite-restriction})? Weightable $T_0$-quasi-metric spaces with summable weight $w \in \ell^1(X)$ --- a rich class in the classical literature~\cite{KunziVajner1994, Vitolo1999} --- supply a concrete non-trivial testbed. The exchange-of-summation step in the proof of Lemma~\ref{lem:conservation} is a Fubini statement about the counting measure which the tail-summability hypothesis is just strong enough to support row-by-row, but not strong enough to re-order the full double sum unconditionally.
\end{question}

\begin{question}[Eulerian-cycle characterisation of null class]\label{q:eulerian}
Beyond the metric case, which finite $T_0$-quasi-metric spaces carry $\penchant \equiv 0$ pointwise? The rotational asymmetric $4$-cycle of Example~\ref{ex:4cycle} is non-metric and has $\penchant \equiv 0$; the natural guess is that an \emph{Eulerian-cycle condition} on the directed signed-weight graph of pair-level disymmetries $\disym_d$ exactly characterises the null class. Can this be made precise, and does it reduce to a combinatorial statement on finite directed signed graphs?
\end{question}

\begin{question}[Rigidity of eventually uniform-positive bijective maps]\label{q:rigidity}
On an infinite $T_0$-quasi-metric space $(X, d)$ which is eventually uniform-positive (every window of some exhaustion has at least one point with positive window-penchant), is every bijective nonexpansive self-map $f \colon X \to X$ necessarily the identity? The base case $(\NN, u)$ is settled affirmatively: any bijective $u$-nonexpansive $f \colon \NN \to \NN$ must satisfy $(f(n) - f(m))^+ \le (n - m)^+$ at every ordered pair, which forces $f(n) \le f(m)$ whenever $n < m$; so $f$ is monotone non-increasing on $\NN$. A bijective monotone non-increasing self-map of $\NN$ does not exist (it would require a maximum element). Hence the identity is the only such map on $(\NN, u)$. The open content is whether this rigidity extends to more structured infinite witnesses, in particular to tail-summable spaces where Question~\ref{q:sigma-finite} asks for a conservation-law lift.
\end{question}

\begin{question}[Penchant-preserving maps]\label{q:penchant-maps}
Call a map $f \colon (X, d) \to (X, d)$ a \emph{$\penchant$-preserving map} if $\penchant(f(x)) = \penchant(x)$ at every $x \in X$. Is the class of $\penchant$-preserving bijective self-maps strictly larger than the class of $q$-isometries? The forward and backward bounds of Theorem~\ref{thm:pairlevel} give equality-iff-$q$-isometry only when both inequalities are equalities at every point; a map that preserves $\penchant$ without preserving each pointwise $\sigma^\to$ and $\sigma^\leftarrow$ separately is not ruled out by Theorem~\ref{thm:pairlevel}. What is the categorical home of $\penchant$-preserving maps --- do they form a subcategory of the bijective nonexpansive self-maps strictly between the $q$-isometries and the $\sigma^\to$-and-$\sigma^\leftarrow$-non-increasing maps?
\end{question}

\begin{question}[Closed forms under structural decompositions]\label{q:structural}
For which natural structural specialisations of $(X, d)$ does the penchant admit a closed-form expression in terms of the structure? Two concrete tests: (i) weightable $T_0$-qms with weight $w$ satisfying $d(x, y) - d(y, x) = w(y) - w(x)$~\cite{KunziVajner1994, Vitolo1999}, where the penchant should reduce to an affine function of $w$; (ii) spaces admitting a decomposition $d(x, y) = f(y) - f(x) + s(x, y)$ with $s$ symmetric, where $\disym_d(x, y) = 2(f(y) - f(x))$ and $\penchant(x) = 2(T - |X| f(x))$ with $T = \sum_{y \in X} f(y)$ a global constant. In both cases the penchant becomes a local trace of a global potential; the open content is whether every finite $T_0$-qms admits such a decomposition and, if not, which classes do.
\end{question}

The five questions sit at different structural depths. Question~\ref{q:sigma-finite} concerns the analytic infrastructure (the series question); Question~\ref{q:eulerian} is a combinatorial-graph characterisation; Question~\ref{q:rigidity} is a rigidity statement extending the $(\NN, u)$ base case; Question~\ref{q:penchant-maps} is a categorical question about the finer structure of $\penchant$-preserving maps; Question~\ref{q:structural} asks for closed-form reductions under natural structural decompositions.

\end{document}